\documentclass[sn-mathphys,Numbered]{sn-jnl}

\usepackage{url}
\usepackage{mathrsfs}
\usepackage{float}
\usepackage{graphics}

\usepackage{graphicx}%
\usepackage{multirow}%
\usepackage{amsmath,amssymb,amsfonts}%
\usepackage{amsthm}%
\usepackage{mathrsfs}%
\usepackage[title]{appendix}%
\usepackage{xcolor}%
\usepackage{textcomp}%
\usepackage{manyfoot}%
\usepackage{booktabs}%
\usepackage{algorithm}%
\usepackage{algorithmicx}%
\usepackage{algpseudocode}%
\usepackage{listings}%

\theoremstyle{thmstyleone}%
\newtheorem{theorem}{Theorem}

\newtheorem{lemma}{Lemma}

\theoremstyle{thmstyletwo}%

\theoremstyle{thmstylethree}%

\theoremstyle{definition}
\newtheorem{question}[theorem]{Question}

\begin{document}

\title[A Free Boundary Problem Approach to Metastasis]{A Free Boundary Problem Approach to the Onset of Cancer Metastasis}

\author*[1]{\fnm{Jesus} \sur{Sierra}}\email{jesus.sierra@cimat.mx}

\affil*[1]{\orgname{CIMAT}, \orgaddress{\street{De Jalisco s/n}, \city{Gto.}, \postcode{36023}, \state{Guanajuato}, \country{Mexico}}}

\abstract{
I introduce a new model of advanced-stage cancer in which cusp formation directly drives necrosis\textemdash mechanical stress-induced cell death\textemdash in the perinecrotic region of the hypoxic tumor core, ultimately triggering aggressive metastasis. These cusps arise from tumor heterogeneity and defective cell extrusion. This combination generates high mechanical stress near the cusp, which ruptures the stiff, thick extracellular matrix boundary and creates pockets of necrotic and viable quiescent hypoxic cells. Consequently, this rupture produces a gradient that drives interstitial fluid from the otherwise isolated hypoxic core. The resulting flow carries necrotic debris and recruits macrophages and neutrophils via chemotaxis, entrapping them near the necrotic-viable cell interface. These immune cells are reprogrammed from antitumoral to protumoral phenotypes. They then drive the formation and migration of highly metastatic circulating tumor cell clusters by inducing partial epithelial-mesenchymal transitions in viable hypoxic cells and promoting enzymatic matrix remodeling. This process establishes a self-sustaining metastasis loop that underpins the poor prognosis of advanced-stage cancer.}



\maketitle

\section{Introduction}

In this paper, I propose and analyze a multiphase free boundary problem modeling the mechanical and biochemical factors that govern the onset of carcinoma metastasis. I specifically investigate the microenvironmental conditions that trigger the formation and shedding of circulating tumor cell (CTC) clusters. Clinically, these collective cellular aggregates exhibit a metastatic potential up to 100 times greater than that of isolated single CTCs \cite{herath2020circulating}. My focus centers on carcinomas\textemdash malignancies of epithelial origin\textemdash which account for approximately 80\textendash 90\% of all human cancers \cite{mendez2022revisiting}.

\begin{figure}[H]
\begin{centering}
\includegraphics[scale=0.7]{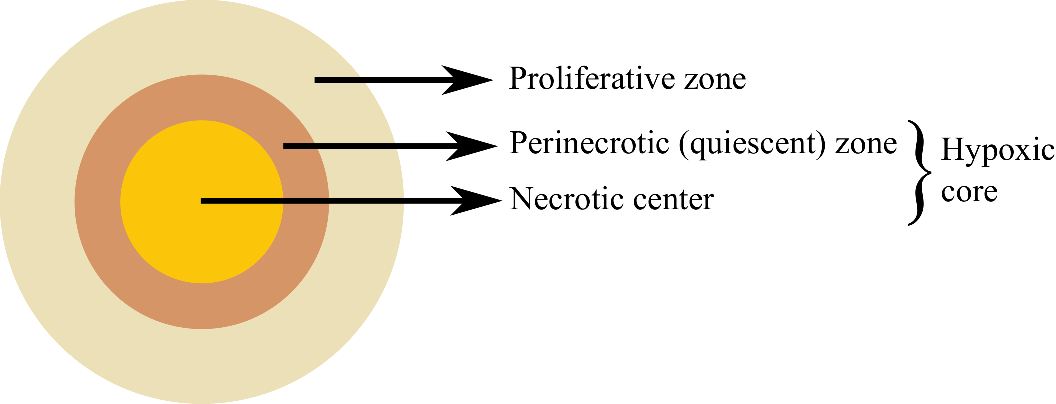}
\par\end{centering}
\caption{Simplified radial concentric zones of classical vascularized tumors.\label{fig:Simplified_structure}}
\end{figure}

Metastasis represents the definitive hallmark of clinical Stage IV disease. At this advanced evolutionary stage, intratumoral heterogeneity manifests as a prominent structural feature, characterized by distinct genetic, epigenetic, and transcriptomic subclones arising from localized microenvironmental selection pressures \cite{dagogo2018tumour}. Crucially, these distinct clonal populations do not exist in a well-mixed state; rather, they are spatially segregated by stroma and elements of the extracellular matrix (ECM) \cite{albini2015cancer,hass2020impact}. Consequently, rather than conforming to idealized, radially symmetric profiles consisting of uniform concentric layers (as depicted in the simplified schematic of Fig. \ref{fig:Simplified_structure}), advanced tumors exhibit highly asymmetric, mosaic-like architectural patterns consisting of distinct interacting sub-populations (see Fig. \ref{fig:FBP}) \cite{ivanov2023intratumor}.

In classical vascularized tumor models, tissue necrosis is traditionally treated as a purely metabolic phenomenon, occurring as a concentric core driven by radial nutrient starvation. However, this simplified perspective fails to account for the complex multi-phase spatial configurations observed in patchy architectures, where distinct cellular subpopulations interact dynamically with a heterogeneous extracellular matrix (ECM). In this work, I deviate from the classical paradigm by demonstrating that tissue necrosis can be triggered mechanically as a localized phase transition induced by structural singularities.

Specifically, I investigate a localized tracking region wherein three distinct cellular lineages\textemdash Population 1, Population 2, and an enclosed Hypoxic Population (Fig. \ref{fig:FBP})\textemdash meet at a localized spatial intersection. Rather than emerging from global nutrient depletion, I show that the sharp geometric confluence of these three phases generates a structural triple-junction cusp. On a continuum mechanics level, this cusp acts as a severe geometric stress concentrator. The resulting asymptotic spike in the local effective stress tensor drives the immediate surrounding hypoxic tissue past its elastic threshold into an irreversible plastic yield regime. It is precisely this localized plastic deformation, concentrated at the triple junction, that compromises cell membrane integrity and forces an immediate transition to a necrotic state, culminating in the structural rupture of the pinning ECM. 

\subsection{Mechanobiological Drivers of the Metastasis Loop}

Crucially, this stress-driven necrotic transition occurs heterogeneously within the perinecrotic region of the hypoxic core. Rather than producing a uniform zone of cell death, the localized geometric shearing forces pockets of viable cells to become structurally isolated and trapped amidst islands of necrotic debris. This patchy, perinecrotic fragmentation acts as the primary catalyst for downstream metastatic progression. Upon reaching the critical failure threshold, the sudden, localized rupture of the pinning ECM induces a rapid release of pressurized interstitial fluid, spilling necrotic debris and damage-associated molecular patterns (DAMPs) into the microenvironment. This localized biochemical shedding chemotactically recruits macrophages and neutrophils directly into the high-stress perinecrotic pockets. Trapped in this inflammatory, mechanically restricted domain, the surviving viable cells interact with the immune infiltrate to initiate the cohesive detachment and subsequent migration of highly aggressive Circulating Tumor Cell (CTC) clusters.

The accumulation of compressive (solid) stress within the evolving tumor mass directly modulates cellular behavior: it inhibits proliferation, drives programmed cell death (apoptosis), and, under severe localized gradients, induces mechanical cell lysis \cite{suwannaphan2025effects}. Within the hypoxic core, chronic solid stress is heavily exacerbated by the mechanical compression and subsequent collapse of the intratumoral vasculature. This microvascular occlusion yields a profound pathophysiological impact, accelerating necrotic cell death under both static and dynamic microenvironmental loading conditions. Unchecked cellular proliferation generates substantial residual and growth-induced solid stresses, which systematically compress lymphatic and blood vessels, thereby establishing severe nutrient-deprived and hypoxic niches. These compressive forces exert intense mechanical loads on the parenchyma, suppressing cell division while actively promoting cell death pathways. Crucially, experimental evidence confirms that applying dynamic compression to carcinoma cells accelerates transition pathways toward necrosis\textemdash a form of cell death explicitly characterized by plasma membrane rupture and the release of intracellular contents \cite{takao2019mechanical}. When these compressive stresses exceed the material threshold or act via oscillatory profiles, necrotic cellular damage is markedly amplified.

This physical environment heavily influences the epithelial-to-mesenchymal transition (EMT) \cite{nickel2015role,sun2016epigenetic}, which serves as a prerequisite for the formation and migration of CTC clusters. Rather than undergoing a complete transition, migrating cells frequently adopt a hybrid or partial EMT state. This hybrid phenotype enables CTC clusters to migrate collectively and resist anoikis in the bloodstream by retaining critical epithelial cohesive elements (e.g., E-cadherin and plakoglobin) while simultaneously exploiting mesenchymal motility. This dual state facilitates collective, amoeba-like intra-tumoral invasion (Fig. \ref{fig:Onset-and-movement}) and systemic dissemination. Crucially, these phenotypic transitions are spatially localized to regions characterized by high mechanical stress gradients and profound hypoxia, indicating that physical constraints are a strict requirement for initiation. For instance, mammary epithelial cells undergo EMT on rigid substrates when stimulated by matrix metalloproteinase-3 (MMP-3), yet remain refractive to transition on soft matrices \cite{lee2012matrix}. Beyond substrate stiffness, localized stress configurations and geometric boundary profiles dictate the exact spatial coordinates of EMT induction \cite{gomez2010tissue}. Once initiated, this process is heavily amplified by M2-polarized tumor-associated macrophages (TAMs)  \cite{padilla2026stochastic,sierra2025tumor}. By secreting pro-tumoral cytokines and growth factors, M2-like TAMs accelerate the EMT cascade and enzymatically remodel the ECM architecture to clear physical pathways for cluster invasion \cite{basak2023tumor,sumitomo2023m2}. Additionally, hypoxic tumor cells exhibit extreme mechanical \cite{yan2022rapid} and physiological \cite{chen2023hypoxic} plasticity, allowing them to rapidly shift phenotypes along the epithelial-mesenchymal axis in response to localized physical stresses.

\begin{figure}[H]
\begin{centering}
\includegraphics[scale=0.6]{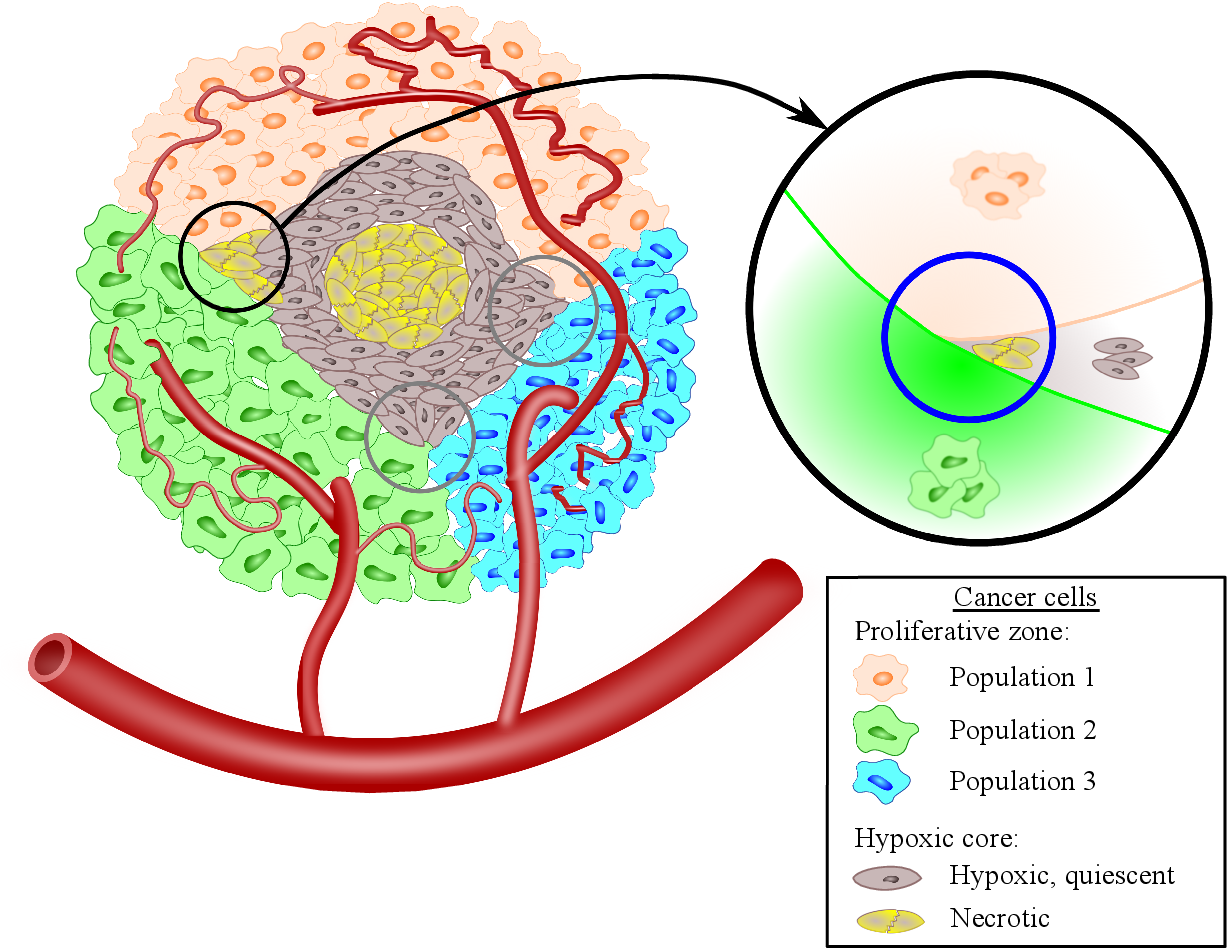}
\par\end{centering}
\caption{Anisotropic compartmentalized configuration of advanced carcinomas. The localized tracking subdomain $\Omega$ isolated by the macroscopic focus area contains three interacting tumor subpopulations meeting at a triple-junction intersection flanking the rigid boundaries of the extracellular matrix.\label{fig:FBP}}
\end{figure}

On the other hand, the mechanobiological link between core necrosis within the hypoxic tumor mass and the generation of CTC clusters is of paramount clinical relevance. Specifically, clinical data demonstrates a sharp correlation between macroscopic necrosis, vascular remodeling, and a prominent increase in CTC abundance \cite{yamamoto2023metastasis}. Consequently, my mathematical model must incorporate the explicit coupling between local solid stress configurations and cell population densities. This coupling operates through stress-induced apoptosis, mechanical necrosis, and a density-dependent suppression of proliferation, effects that are heavily amplified within crowded, hypoxic niches. These localized processes of cellular death and structural collapse prompt the introduction of irreversible, plastic deformations into my continuum framework \cite{gooch2013mechanical,holzapfel2025biomechanics,molnar2021plastic}. These permanent microstructural alterations manifest morphologically as boundary singularities, such as the geometric cusp illustrated in Fig. \ref{fig:FBP}. My focus on this specific spatial domain is reinforced by the insight that CTC clusters originate almost exclusively from hypoxic niches within the primary mass, whereas single circulating cells are predominantly normoxic \cite{donato2020hypoxia}. Furthermore, these central necrotic zones are typically enveloped by a highly degraded and enzymatically remodeled ECM, which establishes low-resistance physical escape routes for collective cell aggregates migrating out of high-density hypoxic environments \cite{yamamoto2023metastasis} (see Fig. \ref{fig:Onset-and-movement}(A)). Biochemically, necrotic cell lysis releases intracellular factors that stimulate interleukin-8 (IL-8) secretion in neighboring viable cells, aggressively accelerating the partial EMT program \cite{ahn2016necrotic}. Thus, the onset and geometric localization of necrosis serve as the primary thermodynamic trigger driving CTC cluster shedding.

\begin{figure}[H]
\begin{centering}
\includegraphics[scale=0.65]{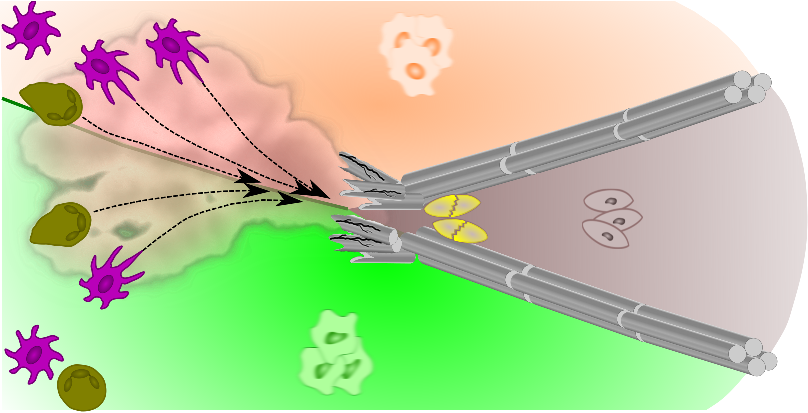}
\par\end{centering}
\caption{\textbf{Mechanical rupture and chemotactic recruitment at the triple-junction cusp singularity.} Intense advective transport and spatial compression drive distinct cellular phases to meet at a sharp spatial intersection, triggering the breakdown of Caffarelli's $\epsilon$-flatness criterion. The resulting geometric stress concentrator drives the localized extracellular matrix (ECM) past its structural threshold, causing it to tear and rupture. Ruptured necrotic cells spill damage-associated molecular patterns (DAMPs), generating a sharp biochemical concentration gradient that chemotactically recruits macrophages (purple) and neutrophils (olive) directly into the high-stress perinecrotic pocket \cite{guan2025tissue,tazzyman2014macrophage}.\label{fig:chemotaxis}}
\end{figure}

\subsection{Homeostatic Failure, Cusp Topology, and Model Scope}

Notably, a dense, rigid ECM architecture initially shields hypoxic cancer cells from mechanical failure and subsequent necrosis \cite{mai2024modulating,zhang2025extracellular}. Under chronic hypoxia, activated cancer-associated fibroblasts (CAFs) and tumor cells overexpress and realign collagen fibrils, increasing the localized stiffness and thickness of the matrix. This structurally reinforced ECM acts as a protective shell against uniform isotropic pressure. Therefore, when the ECM undergoes structural failure and adjacent hypoxic cells at the perinecrotic boundary undergo necrosis, it signifies an extraordinary, highly localized accumulation of anisotropic shear and compressive stress (see Fig. \ref{fig:chemotaxis}). Mathematically, this catastrophic stress focus is achieved via the formation of a geometric cusp (Fig. \ref{fig:FBP}). My analysis demonstrates that cusp formation, and the subsequent metastatic cascade, is heavily modulated by the tumor's bulk modulus (its intrinsic resistance to uniform volumetric compression). This provides a clear mechanical rationale for the inverse relationship observed between a tumor's bulk modulus and metastatic abundance reported in clinical literature \cite{fenner2014macroscopic}.

To rigorously characterize this microenvironment at the onset of metastasis, I must synthesize the theory of multiphase free boundary problems with non-linear continuum biomechanics. The former captures the macroscopic morphology of heterogeneous tumor growth, while the latter models the microscopic effects of compressive stress fields on multi-lineage tissues and intercellular mechanotransduction. I focus on the localized subdomain in Fig. \ref{fig:FBP} (enclosed by the black circle), where the boundary cusp (blue circle) isolates a region of severe mechanical necrosis. The physical relevance of this geometric configuration is supported by in vitro templates \cite{gomez2010tissue}, where epithelial monolayers arranged in rectilinear geometries and stimulated with TGF-$\beta$ undergo EMT almost exclusively at corners and high-curvature edges. These regions correspond precisely to zones of maximum localized stress concentration, emphasizing the need for theoretical models that explicitly link boundary geometry with cellular plasticity.

In healthy epithelial homeostasis and morphogenesis, the accumulation of compressive stress within hyper-dense regions typically induces localized tissue folding or cusp-like geometries, which are subsequently resolved via homeostatic cell extrusion. Under crowded environmental constraints, such as those governing intestinal villus dynamics, localized increases in cell packing trigger the mechanical extrusion of excess viable or apoptotic cells to preserve a constant homeostatic cell number \cite{fadul2018forces,zulueta2022role}. During this process, epithelial monolayers develop high-density, high-curvature configurations that act as focus points for mechanical stress. Compressive loads trigger extrusion by activating apical actomyosin constriction in neighboring cells, which systematically squeezes the target cell out of the monolayer. When driven by overcrowding-induced apoptosis, the dying cell broadcasts a sphingosine-1-phosphate (S1P) chemical signal to its immediate neighbors. This instructs the surrounding actin ring to contract coordinately, ejecting the cell without compromising epithelial barrier integrity. This extrusion mechanism acts as a critical biophysical \textquotedblleft safety valve,\textquotedblright{} limiting spatial compaction and mitigating local stress concentrations \cite{grata2025epithelial}.

\begin{figure}[H]
\begin{centering}
\includegraphics[width=\textwidth]{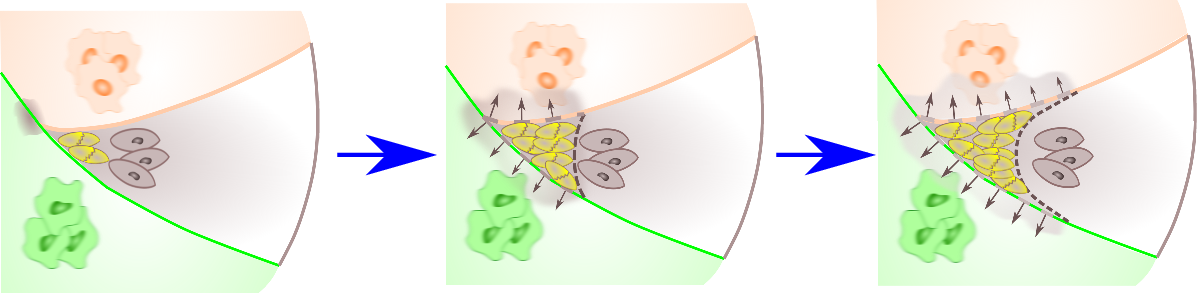}
\par\end{centering}
\caption{Necrosis propagation and structural changes near the hypoxic core's boundary. \textbf{(i) Perinecrotic region:} Cell death is driven by mechanical stress \cite{takao2019mechanical} and amplified by hypoxia and nutrient deprivation \cite{hansem2019intratumor}. The onset of this phenomenon leads to extracellular matrix (ECM) rupture, releasing interstitial fluid with necrotic byproducts. This release drives macrophage and immune cell recruitment (chemotaxis, see Fig. \ref{fig:chemotaxis}). \textbf{(ii) Coagulative necrosis:} Characterized by \textquotedblleft ghost\textquotedblright{} cells that retain their structural outline but lose their nucleus. Following ECM breakdown, interstitial fluid escapes, reducing tissue porosity and permeability. This, combined with ghost cells, forms the dry, firm, yellowish tissue indicative of coagulative necrosis. \textbf{(iii) ECM degradation:} The breakdown of the ECM increases local porosity, creating gaps and larger channels. This leaky environment facilitates the movement of Circulating Tumor Cluster (CTC) clusters, enabling them to invade surrounding tissue.\label{fig:Necrosis_prop}}
\end{figure}

Crucially, this biomechanical safety valve is systematically defective or downregulated in carcinomas \cite{gu2015defective}. This homeostatic failure, when coupled with rapid clonal heterogeneity and unmitigated spatial overcrowding, leads me to propose that the onset of systemic metastasis is fundamentally linked to the unalleviated formation of boundary cusps along the hypoxic-necrotic interface (Fig. \ref{fig:FBP}). I emphasize that my present focus is strictly isolated to the onset of metastasis driven by boundary-localized necrosis near the hypoxic core interface (see Fig. \ref{fig:Necrosis_prop}); hence, the long-term spatial propagation of necrosis deeper into the core domain falls outside the scope of the current study.

I specifically model coagulative necrosis, the predominant necrotic phenotype observed in clinical carcinomas \cite{caruso2014mechanisms}. Coagulative necrosis produces firm, dehydrated, and structurally cohesive tissue composed of \textquotedblleft ghost\textquotedblright{} cellular architectures that retain their outer plasma membrane outlines despite losing their nuclei. Unlike liquefactive necrosis\textemdash which induces rapid tissue liquefaction\textemdash coagulative necrosis preserves the macrostructural mechanical skeleton of the tissue for several days. Accordingly, I treat this necrotic zone as a porous medium characterized by a sharp, discontinuous reduction in both baseline porosity ($\phi$) and fluid permeability ($\kappa$) \cite{miller2017mechanisms}. I formulate the local permeability as an explicit, highly non-linear function of the changing porosity via a biological variant of the Kozeny-Carman relationship:
\[
\kappa\left(\phi\right)=C_{0}\frac{\phi^{3}}{\left(1-\phi^{2}\right)}.
\]
Conversely, in malignancies such as glioblastomas, tissue degradation follows a liquefactive path, requiring the mathematical introduction of a phase transition from a poroelastic solid to a highly viscous, liquid-like mass \cite{chiche2010tumour,feldman2024hypoxia}. This distinct mathematical regime will be explored in future work.

In its native state, the extracellular matrix acts as a fibrous, poroelastic material displaying a prominent non-linear \textquotedblleft toe region\textquotedblright{} in its characteristic stress-strain profile, driven by the mechanical uncrimping of constituent collagen fibrils under low initial loads \cite{kozyrina2020mechanobiology}. However, because my model addresses advanced-stage carcinoma progression, I assume a regime where the local collagen architecture flanking the hypoxic boundary (Fig. \ref{fig:FBP}) is already completely straightened, aligned, and mechanically extended. Furthermore, it is important to consider that necrosis is driven by an intricate interplay of mechanical and biochemical factors. Hence, modeling necrosis as a plastic deformation should account for both factors using an effective stress comprising mechanical and biochemical components.

\begin{figure}[H]
\begin{centering}
\includegraphics[width=\textwidth]{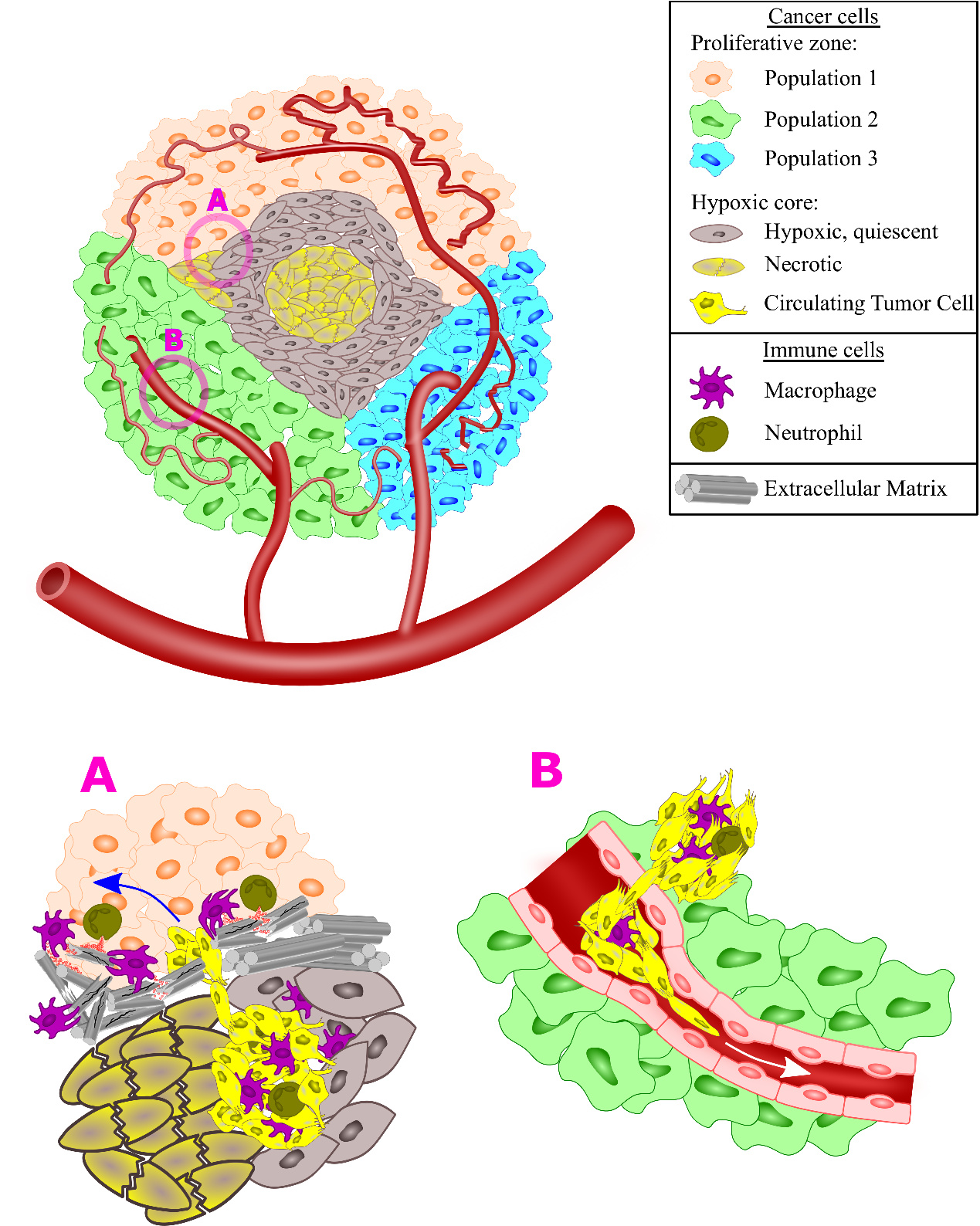}
\par\end{centering}
\caption{\textbf{Onset and collective, amoeba-like migration \cite{dornier2022cell,hapeman2023model} of a heterotypic circulating tumor cell (CTC) cluster.} The global macro-microscopic self-sustaining loop. Microscopic subdomain \textbf{A} outlines the perinecrotic pockets launching the partial epithelial-to-mesenchymal transition (EMT), while subdomain \textbf{B} maps the heterotypic circulating tumor cell (CTC) clusters breaking into the leaky blood vessels.\label{fig:Onset-and-movement}}
\end{figure}

\begin{figure}[H]
\begin{centering}
\includegraphics[scale=0.4]{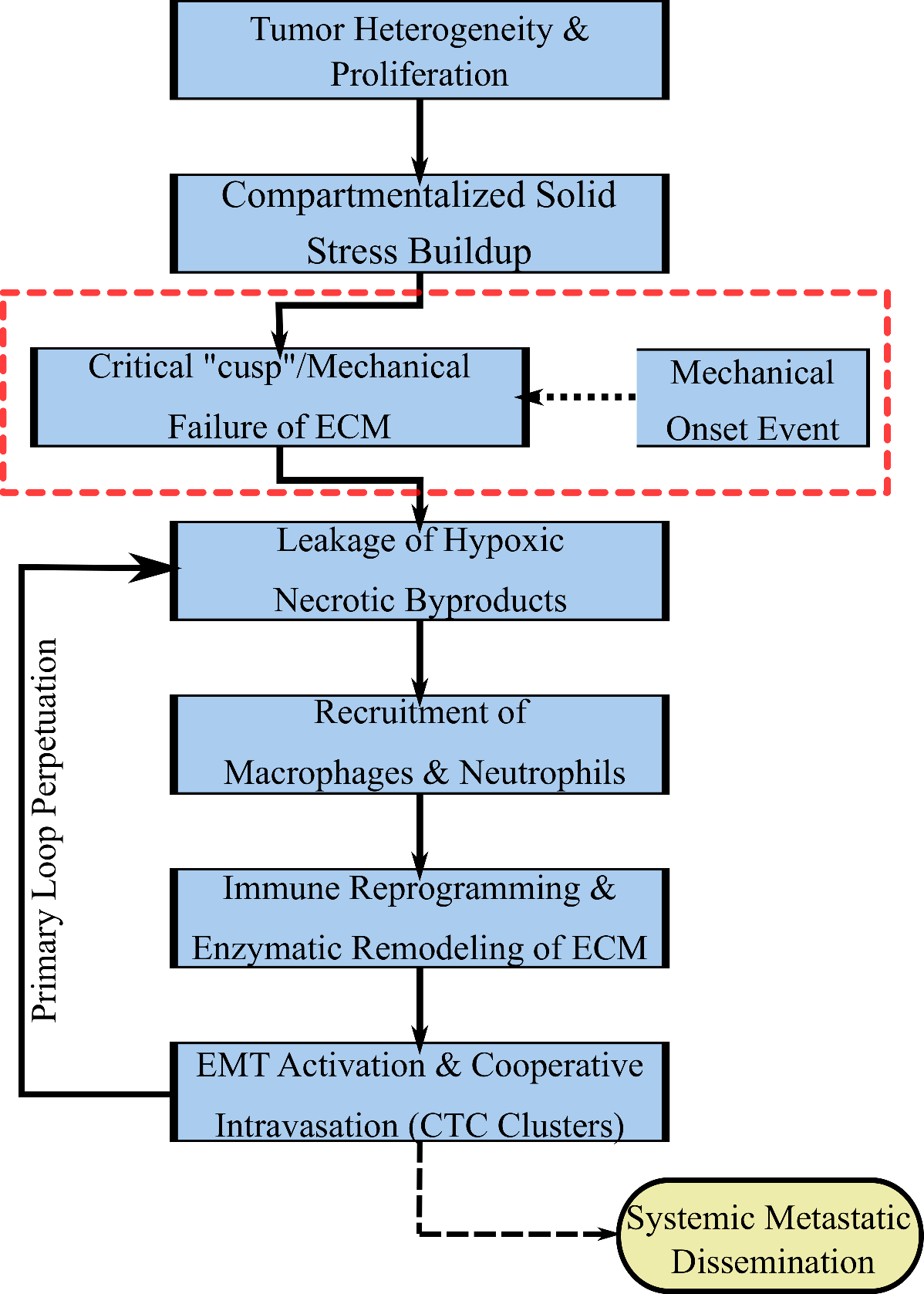}
\par\end{centering}
\caption{Proposed flow diagram for advanced cancer evolution. The red dashed rectangle marks the mechanical onset event (Fig. \ref{fig:chemotaxis}) that initiates the self-sustaining metastasis loop (Fig. \ref{fig:Onset-and-movement})\textemdash the pivotal trigger of metastasis and the main focus of this project. This scenario is replicated in the regions shown by gray circles in Fig. \ref{fig:FBP}. The number of these regions may increase as the tumor advances, leading to a poor prognosis for advanced-stage cancer.\label{fig:flow_diag}}
\end{figure}

Moreover, macroscopic necrosis within the hypoxic core should not be idealized as a simply connected, bounded region; rather, it manifests as a spatial distribution of distinct necrotic patches. While a large central necrotic patch provides an adequate first-order approximation for macro-scale models, the primary driver of systemic metastasis involves the highly heterogeneous pockets of necrotic debris and viable quiescent cells located near the peripheral boundary (the perinecrotic zone). In this region, the highly localized, patchy topology of necrosis is a fundamental structural feature. Furthermore, while chronic central necrosis may develop long before the onset of metastatic spread \cite{yamamoto2023metastasis}, the critical transition to a malignant phenotype is governed by localized boundary events. Fig. \ref{fig:flow_diag} illustrates my proposed mechanobiological flow diagram for advanced cancer evolution, emphasizing the localized mechanical onset event (Fig. \ref{fig:chemotaxis}) that actively initiates the self-sustaining metastasis loop (Fig. \ref{fig:Onset-and-movement}). This localized scenario is replicated across multiple spatial domains, represented by the gray circles in Fig. \ref{fig:FBP}. The proliferation of these individual necrotic patches as the disease advances scales with tumor progression, ultimately underpinning the poor clinical prognosis characteristic of Stage IV cancer.

As illustrated in Figs.~\ref{fig:FBP} and~\ref{fig:chemotaxis}, rather than acting as a classic, static contact obstacle constraint, the dynamic balance of active advective transport (P{\'e}clet number $\mathit{Pe} \gg 1$~\cite{li2026modeling}) and intense mechanical compression forces three phases to meet at a sharp spatial intersection. The core analytical problem involves tracking the moving boundary at this intersection, where the dynamic forces generate a structural triple-junction cusp. On an analytical level, this cusp represents the precise breakdown of Caffarelli's $\epsilon$-flatness criterion, where the regular, smooth $C^{1,\gamma}$ boundary degenerates into a singular set $\Sigma(t)$.

\begin{question}Can the singular set $\Sigma(t)$ of a multi-phase (Darcy/Brinkman) system be rigorously localized, and does the asymptotic spike in the effective stress tensor at these triple-junction cusps provide a universal mathematical condition for mechanical tissue failure and collective cell shedding?\end{question}

Let $\Gamma(t)$ represent the moving interface of the multi-phase system. My goal is to show that there exists a finite time $T^* > 0$ such that $\Gamma(t)$ fails the Caffarelli $\epsilon$-flatness condition at a singular point $x^* \in \Sigma(T^*)$, forming a geometric triple-junction cusp. The localized effective stress tensor $\mathbf{\sigma}$ satisfies $\lim_{x \to x^*} \|\mathbf{\sigma}(x)\| = +\infty$, driving the surrounding tissue past its elastic threshold into an irreversible plastic yield regime that structurally ruptures the extracellular matrix (ECM). In this paper, I focus on the stationary part of this problem.

By characterizing the deep analytical conditions that trigger these structural singularities, this project moves beyond descriptive biology. It uncovers a self-sustaining mechanical metastasis loop (Fig.~\ref{fig:flow_diag}) that can directly guide downstream experimental designs, clinical diagnostics, and novel interventions to mechanically arrest tumor dissemination before cluster shedding occurs.

\section{Modeling}

I model the primary tumor mass and its local microenvironment as a bounded domain $\Omega \subset \mathbb{R}^3$ containing distinct, interacting, fully saturated biphasic poroelastic domains representing the cellular populations and the extracellular matrix (ECM) \cite{li2026modeling}. Following the multiscale continuum framework established by Li et al. \cite{li2026modeling}, I assume both the solid matrix framework and the interstitial fluid phase are intrinsically incompressible. Total tissue deformation and stress relaxation over long physiological timescales are fundamentally governed by fluid efflux driven by chemical potential gradients \cite{li2026modeling}.

\subsection{Mass and Momentum Balance Equations}
Let $\phi_i(\mathbf{x},t)$ denote the local volume fraction of the solid phase for tissue population $i \in \{1, 2, H, N\}$, where indices represent Population 1, Population 2, the Hypoxic Population, and the Necrotic phase respectively. Let $\mathbf{u}_i$ denote the solid phase displacement, $\mathbf{v}$ denote the common interstitial fluid velocity field, and $P$ denote the interstitial fluid pressure.

From the incompressibility of both phases, the conservation of mass for the solid and fluid phases yields:
\begin{equation} \label{eq:mass_solid}
\frac{\partial \phi_i}{\partial t} + \nabla \cdot \left(\phi_i \frac{\partial \mathbf{u}_i}{\partial t}\right) = S_i(\phi_i, \mathbf{\sigma}_{eff}, \mathcal{C}),
\end{equation}
\begin{equation} \label{eq:mass_fluid}
\nabla \cdot \mathbf{v} = \sum_{i} S_i,
\end{equation}
where $S_i$ represents the volumetric source/sink term modeling cell proliferation, stress-induced apoptosis, and mechanical necrosis. Crucially, $S_i$ depends explicitly on the effective localized stress tensor $\mathbf{\sigma}_{eff}$ and local nutrient/chemokine concentrations $\mathcal{C}$ in $\mathbb{R}^3$.

Neglecting inertial effects at the cellular scale, the conservation of momentum for the multi-phase system is described by a coupled Darcy-Brinkman regime to account for varying tissue densities and internal shearing near structural singularities:
\begin{equation} \label{eq:momentum}
\nabla \cdot \mathbf{\sigma}_{eff} - \nabla P - \frac{\phi_f}{\kappa(\phi)} \mathbf{v} + \mu_f \nabla^2 \mathbf{v} = \mathbf{0},
\end{equation}
where $\phi_f = 1 - \sum \phi_i$ is the fluid porosity, $\mu_f$ is the fluid viscosity, and $\kappa(\phi)$ is the non-linear tissue permeability governed by the biological Kozeny-Carman variant defined in Section 1.

\subsection{Necrosis as an Irreversible Plastic Yield Phenomenon}
Following the kinematic framework of finite plasticity, I decompose the total strain rate of the hypoxic core population into elastic and plastic parts. I hypothesize that tissue necrosis is not a passive metabolic event, but rather the macrostructural consequence of an irreversible plastic yield regime triggered by geometric stress concentration.

Let $\mathbf{\epsilon}$ be the total strain tensor of the hypoxic population, decomposed as $\mathbf{\epsilon} = \mathbf{\epsilon}^e + \mathbf{\epsilon}^p$, where $\mathbf{\epsilon}^p$ represents the permanent plastic deformation tensor. I define a von Mises-type yield function $\mathcal{F}(\mathbf{\sigma}_{eff})$ governing the threshold for cell membrane mechanical rupture:
\begin{equation} \label{eq:yield_func}
\mathcal{F}(\mathbf{\sigma}_{eff}) = \|\mathbf{\sigma}_{eff}'\| - \sigma_Y(\mathcal{C}),
\end{equation}
where $\mathbf{\sigma}_{eff}' = \mathbf{\sigma}_{eff} - \frac{1}{3}\text{tr}(\mathbf{\sigma}_{eff})\mathbf{I}$ is the deviatoric effective stress tensor, and $\sigma_Y(\mathcal{C})$ is the tissue yield stress, which is systematically lowered under profound hypoxic conditions ($\mathcal{C} \to \mathbf{0}$).

The plastic flow rule governing the irreversible evolution of the necrotic phase volume fraction $\phi_N$ is coupled directly to the plastic strain rate $\dot{\mathbf{\epsilon}}^p$:
\begin{equation} \label{eq:necrosis_source}
S_N = -\mathcal{G}(\mathcal{F}) \phi_H \text{tr}(\dot{\mathbf{\epsilon}}^p) \mathcal{H}(\mathcal{F}),
\end{equation}
where $\mathcal{G}$ is a physiological conversion scaling factor, and $\mathcal{H}$ is the Heaviside step function. Equation \eqref{eq:necrosis_source} explicitly states that when the effective stress focus violates the elastic limit ($\mathcal{F} > 0$), the severe localized plastic shearing drives instantaneous cell lysis, transforming viable hypoxic volume fraction $\phi_H$ directly into the cohesive, low-permeability necrotic phase $\phi_N$ ($S_H = -S_N$).

\subsection{Poroelastic Stress Relaxation and Chemokine Transport}
Following \cite{li2026modeling}, compression-induced mechanical loading alters the chemical potential of the fluid solvent $\mu_w$, establishing a gradient that drives convective transport. I close the system by defining the explicit thermodynamic constitutive relation for the chemical potential of the fluid phase as a function of the interstitial pressure and the solid dilatational strain:
\begin{equation} \label{eq:chem_potential}
\mu_w = \mu_w^0 + P\Omega_w - \alpha K \text{tr}(\mathbf{\epsilon}^e)\Omega_w,
\end{equation}
where $\mu_w^0$ is the baseline reference potential, $\Omega_w$ is the molar volume of water, $K$ is the bulk modulus of the biopolymer network, and $\alpha$ is the Biot-Willis effective stress coefficient \cite{li2026modeling}. The interstitial fluid flux relative to the moving solid skeleton then follows Darcy's law in $\mathbb{R}^3$:
\begin{equation} \label{eq:darcy}
\phi_f \left(\mathbf{v} - \frac{\partial \mathbf{u}_i}{\partial t}\right) = -\frac{\kappa(\phi)}{\Omega_w} \nabla \mu_w.
\end{equation}

To capture the downstream biochemical metastasis loop initiated by mechanical failure at the boundary, I implement an advection-diffusion framework for the concentrations of damage-associated molecular patterns (DAMPs) and pro-migratory cytokines (e.g., IL-8), denoted by $C_k$:
\begin{equation} \label{eq:transport}
\frac{\partial C_k}{\partial t} + \mathbf{v} \cdot \nabla C_k = D_k \nabla^2 C_k + R_k(S_N),
\end{equation}
where $D_k$ is the molecular diffusion coefficient, and $R_k(S_N)$ represents the aggressive localized shed rate of signaling molecules proportional to the plastic necrosis conversion rate $S_N$. The relative strength of this convective transport to diffusive transport is indexed by the localized P{\'e}clet number:
\begin{equation} \label{eq:peclet}
\mathit{Pe} = \frac{\|\mathbf{v}\| L}{D_k},
\end{equation}
where $L$ is the characteristic geometric length scale of the triple-junction intersection. Near the boundary cusp singularity where Caffarelli's $\epsilon$-flatness condition breaks down, the asymptotic spike in effective stress drives an extreme localized fluid efflux, ensuring a regime where $\mathit{Pe} \gg 1$, making advective transport the structural driver of macrophage recruitment.

\subsection{Free Boundary and Singular Cusp Conditions}
Let $\Gamma(t) \subset \mathbb{R}^3$ define the two-dimensional moving free surface separating the hypoxic core population from the surrounding cellular architectures. The kinematic condition tracking the evolution of the interface is given by:
\begin{equation} \label{eq:kinematic}
\left( \frac{\partial \mathbf{X}_{\Gamma}}{\partial t} - \mathbf{v} \right) \cdot \mathbf{n} = 0,
\end{equation}
where $\mathbf{X}_{\Gamma}$ tracks the spatial coordinates of the surface, and $\mathbf{n}$ is the outward unit normal vector. At the stationary limit of my problem, the mechanical equilibrium across the interface satisfies the jump condition:
\begin{equation} \label{eq:jump}
\left[ \mathbf{\sigma}_{eff} - P\mathbf{I} \right] \cdot \mathbf{n} = \gamma \mathcal{H} \mathbf{n},
\end{equation}
where $\gamma$ is the effective cellular surface tension, $\mathbf{I}$ is the identity tensor, and $\mathcal{H}$ denotes the mean curvature of the surface interface. The onset of metastasis is characterized by a finite time $T^* > 0$ such that the geometric mean curvature blows up ($\mathcal{H} \to \infty$) along a singular set $\Sigma(T^*) \subset \Gamma(T^*)$, forming a sharp triple-junction edge cusp that triggers structural plastic failure.

\subsection{Analytical Formulation and Relation to Caffarelli Elliptic Frameworks}
At the stationary limit, my formulation can be viewed as a non-linear, vector-valued extension of the classical one-phase elliptic free boundary problems detailed in the foundational framework of Caffarelli and Salsa \cite{caffarelli2005geometric}. In the classic setting, the scalar potential satisfies an elliptic system in the positive phase, while its gradient exhibits a sharp jump condition across the free interface.

In my multi-phase architecture, by taking the divergence of the coupled momentum equation \eqref{eq:momentum} and substituting the Darcy-like transport relation \eqref{eq:darcy}, the stationary chemical potential $\mu_w$ and the fluid pressure $P$ satisfy a system of coupled, degenerate second-order elliptic equations in the viable tissue domain $\Omega_H := {\mathbf{x} \in \Omega : \phi_H(\mathbf{x}) > 0}$.

Crucially, the interface condition \eqref{eq:jump} acts as the structural analog to Caffarelli's gradient jump condition. The breakdown of Caffarelli's $\epsilon$-flatness criterion in this setting implies that the boundary $\Gamma = \partial \Omega_H$ ceases to be locally a Lipschitz graph. Instead, the geometric confluence of the three distinct cellular lineages forces the solution to deviate from the standard $C^{1,1}$ or $C^{1,\gamma}$ regularity classes characteristic of smooth obstacle or Bernoulli profiles, generating an isolated singular set $\Sigma$ characterized by the triple-junction cusp topology.

To establish a rigorous mathematical foundation, I focus my analytical investigation on the stationary limit of the system, capturing the state of the multi-phase tissue at the critical snapshot in time $T^*$ where the interface $\Gamma$ exhibits a structural cusp. Let $V_{\mathbf{u}}$ and $V_{\mathbf{v}}$ denote the appropriate Sobolev spaces for the stationary solid displacement and fluid velocity fields satisfying the essential boundary conditions, and let $L^2_0(\Omega)$ be the space for the pressurized fields.

The stationary variational problem seeks $(\mathbf{u}i, \mathbf{v}, P, C_k) \in V{\mathbf{u}} \times V_{\mathbf{v}} \times L^2_0(\Omega) \times H^1(\Omega)$ such that for all test functions $(\mathbf{\psi}, \mathbf{\phi}, q, \eta)$, the following system holds:
\begin{equation} \label{eq:variational_momentum}
\int_{\Omega} \mathbf{\sigma}{eff}(\mathbf{u}i) : \nabla \mathbf{\psi} , d\mathbf{x} - \int{\Omega} P (\nabla \cdot \mathbf{\psi}) , d\mathbf{x} = 0,
\end{equation}
\begin{equation} \label{eq:variational_fluid}
\int{\Omega} \mu_f \nabla \mathbf{v} : \nabla \mathbf{\phi} , d\mathbf{x} + \int_{\Omega} \frac{\phi_f}{\kappa(\phi)} \mathbf{v} \cdot \mathbf{\phi} , d\mathbf{x} - \int_{\Omega} P (\nabla \cdot \mathbf{\phi}) , d\mathbf{x} = 0,
\end{equation}
\begin{equation} \label{eq:variational_continuity}
\int_{\Omega} q \left( \nabla \cdot \mathbf{v} - \sum_{i} S_i \right) , d\mathbf{x} = 0,
\end{equation}
\begin{equation} \label{eq:variational_transport}
\int_{\Omega} D_k \nabla C_k \cdot \nabla \eta , d\mathbf{x} + \int_{\Omega} (\mathbf{v} \cdot \nabla C_k) \eta , d\mathbf{x} = \int_{\Omega} R_k(S_N) \eta , d\mathbf{x}.
\end{equation}

To establish a comprehensive analytical foundation, I formulate my coupled variational framework \eqref{eq:variational_momentum}--\eqref{eq:variational_transport} in a generalized domain $\Omega \subset \mathbb{R}^d$ for $d \in \{2, 3\}$. While the physical realization of carcinoma architecture is inherently three-dimensional ($d=3$), the localized cross-sectional mechanics flanking the structural triple-junction intersection can be elegantly captured via a planar reduction ($d=2$). This dimensional reduction provides a mathematically tractable domain for stable adaptive finite element discretization, while preserving the essential topological properties of the boundary singularity.

By isolating this stationary configuration across both dimensional regimes, the core analytical objective of this project shifts to characterizing the structural and topological behavior of the solutions near the singular boundary set $\Sigma$. Specifically, I pose the following open problems to guide the subsequent regularity analysis:
\begin{enumerate}
\item \textbf{Existence of Weak Stationary Solutions:} Prove that for a fixed, singular boundary geometry $\Gamma$ containing a triple-junction cusp in $\mathbb{R}^d$, there exists a unique weak solution to the coupled Darcy-Brinkman-Plasticity variational system under the curvature-driven jump condition \eqref{eq:jump}.
\item \textbf{Localization and Hausdorff Dimension of $\Sigma$:} Characterize the geometric structure and bound the Hausdorff dimension $\mathcal{H}^{\dim}(\Sigma)$ of the singular set where Caffarelli's $\epsilon$-flatness criterion breaks down. Specifically, evaluate if the blow-up set $\Sigma$ manifests as an isolated zero-dimensional singular point when $d=2$, or propagates as a self-intersecting, one-dimensional singular ridge curve when $d=3$.
\item \textbf{Blow-up Scaling and Asymptotic Profiles:} By introducing a localized self-similar blow-up scaling argument centered at a singular coordinate $\mathbf{x}^* \in \Sigma$, prove that the asymptotic spike in the effective stress tensor $\mathbf{\sigma}_{eff}$ obeys a universal power-law profile, thereby establishing that mechanical tissue failure \eqref{eq:yield_func} is an unavoidable structural consequence of the multi-phase boundary intersections.
\end{enumerate}
By resolving these stationary questions, I aim to establish a rigorous topological link between the continuum mechanics of poroelastic biopolymers and the geometric measure theory of singular free boundaries.

\subsection{Equivalence of Weak and Viscosity Solutions in Regular Subdomains}
While the global behavior of the triple-junction cusp and the resulting plastic tissue failure must be captured via weak variational solutions $H^1(\Omega)$, characterizing the smooth regularity of the free surface $\Gamma$ away from the singular set $\Sigma$ can be elegantly achieved through the framework of viscosity solutions. Let $\Omega_{reg} \subset \Omega \setminus \Sigma$ denote a localized, regular open subdomain where the effective stress tensor remains strictly bounded below the plastic yield threshold, $\|\mathbf{\sigma}_{eff}\| < \sigma_Y(\mathcal{C})$.

In this regular regime, the coupled Darcy-Brinkman-Elasticity equations reduce to a system of strongly elliptic, second-order partial differential equations with continuous coefficients. I define the viscosity solution framework for my stationary potentials using the classical comparison principle over continuous test functions.

\begin{theorem}[Weak-to-Viscosity Regularity Transfer]
Let $\mathbf{U} = (\mathbf{u}_i, \mathbf{v}, P, C_k) \in \mathbf{X}(\Omega)$ be a weak stationary solution satisfying the variational system \eqref{eq:variational_momentum}--\eqref{eq:variational_transport}. Then, in every regular subdomain $\Omega_{reg}$ where the plastic source term vanishes ($S_N = 0$), the weak solution components are locally continuous, $\mathbf{U} \in [C^0(\Omega_{reg})]^d$, and satisfy the system in the sense of viscosity solutions.
\end{theorem}

\begin{proof}[Proof Sketch]
The proof relies on localized elliptic regularity bootstrap arguments. Within $\Omega_{reg}$, the coefficients governing the biphasic biopolymer framework are locally smooth and bounded, and the system is free from the discontinuous Heaviside plastic yield constraints. Applying De Giorgi-Nash-Moser interior regularity theorems to the coercive mixed formulation guarantees that the weak components $\mathbf{u}_i$ and $\mathbf{v}$ are locally H{\"o}lder continuous ($C^{0,\alpha}(\Omega_{reg})$). Because every H{\"o}lder continuous weak solution to a linear or quasi-linear strongly elliptic system with continuous coefficients automatically satisfies the comparison principle against smooth sub- and super-solutions, it follows that my variational solution is a unique viscosity solution within the regular domain. This local equivalence allows me to utilize Caffarelli's classical viscosity comparison tools to establish that the free boundary $\Gamma \cap \Omega_{reg}$ is locally a $C^{1,\gamma}$ smooth graph, completing the regularity transfer away from the singularity.
\end{proof}

\subsection{Mathematical Setting and Functional Analytic Framework}

To establish a rigorous framework for the stationary variational problem \eqref{eq:variational_momentum}--\eqref{eq:variational_transport} in a bounded domain $\Omega \subset \mathbb{R}^d$ ($d \in \{2,3\}$), I must precisely define the underlying functional spaces. Let $H^1(\Omega) = W^{1,2}(\Omega)$ denote the standard Sobolev space of square-integrable functions with square-integrable weak first derivatives, and let $H^1_0(\Omega)$ be its subspace containing functions with zero trace on the exterior Dirichlet boundary $\partial \Omega$.

For the coupled multi-phase mechanics, the solid displacements and fluid velocities require vector-valued counterparts, which I denote as $\mathbf{H}^1(\Omega) = [H^1(\Omega)]^d$. The interstitial fluid pressure $P$ acts as a Lagrange multiplier enforcing the mass conservation constraint, necessitating the standard space of zero-mean square-integrable functions to ensure uniqueness:
\begin{equation}
    L^2_0(\Omega) = \left\{ q \in L^2(\Omega) : \int_{\Omega} q \, d\mathbf{x} = 0 \right\}.
\end{equation}

I define the product space for my monolithic stationary state vector as $\mathbf{X}(\Omega) := \mathbf{H}^1(\Omega) \times \mathbf{H}^1(\Omega) \times L^2_0(\Omega) \times H^1(\Omega)$, equipped with the graph norm:
\begin{equation}
    \|\mathbf{U}\|_{\mathbf{X}}^2 = \|\mathbf{u}_i\|_{\mathbf{H}^1}^2 + \|\mathbf{v}\|_{\mathbf{H}^1}^2 + \|P\|_{L^2}^2 + \|C_k\|_{H^1}^2.
\end{equation}

\begin{lemma}[Coercivity and Functional Well-Posedness]
Let the non-linear tissue permeability satisfy $0 < \kappa_{min} \leq \kappa(\phi) \leq \kappa_{max} < \infty$, and assume the effective stress tensor $\mathbf{\sigma}_{eff}(\mathbf{u}_i)$ obeys a continuous, strongly elliptic constitutive law. Then, for a fixed free boundary geometry $\Gamma \in C^{1,\gamma}$, the bilinear form $a(\cdot, \cdot): \mathbf{X}(\Omega) \times \mathbf{X}(\Omega) \to \mathbb{R}$ corresponding to the linearized parts of the coupled momentum and fluid potentials \eqref{eq:variational_momentum}--\eqref{eq:variational_fluid} satisfies a discrete Inf-Sup condition:
\begin{equation}
    \sup_{\mathbf{\Phi} \in \mathbf{H}^1(\Omega)} \frac{\int_{\Omega} P (\nabla \cdot \mathbf{\Phi}) \, d\mathbf{x}}{\|\mathbf{\Phi}\|_{\mathbf{H}^1}} \geq \beta_{LBB} \|P\|_{L^2}, \quad \forall P \in L^2_0(\Omega),
\end{equation}
where $\beta_{LBB} > 0$ is a constant depending purely on the domain geometry $\Omega$.
\end{lemma}

\begin{proof}[Proof Sketch]
The proof follows from a generalized application of the Lax-Milgram theorem coupled with the Babu\v{s}ka-Brezzi mixed finite element theory. Strong ellipticity of the solid biopolymer framework guarantees standard coercivity over $\mathbf{H}^1(\Omega)$ for the solid phase. For the fluid phase, the coupled Darcy-Brinkman operator contains a symmetric second-order viscous term $\mu_f \nabla^2 \mathbf{v}$ and a positive zeroth-order absorption term $\frac{\phi_f}{\kappa(\phi)}\mathbf{v}$. Since the permeability is bounded away from zero, the fluid bilinear form is strictly coercive over $\mathbf{H}^1(\Omega)$. The closure of the saddle-point structure is guaranteed by the existence of a continuous right-inverse of the divergence operator from $L^2_0(\Omega)$ into $\mathbf{H}^1_0(\Omega)$, concluding that the linear subset of the stationary system possesses a unique weak solution.
\end{proof}

\section{Numerical Discretization and Algorithmic Framework}

To numerically validate the stationary variational framework \eqref{eq:variational_momentum}--\eqref{eq:variational_transport} and characterize the stress blow-up profile at the singular triple-junction set $\Sigma$, I develop a specialized adaptive finite element framework. Standard uniform mesh discretizations fail near geometric cusps due to severe grid distortion and the failure of classical polynomial approximation properties across the singular interface. To overcome these limitations, I implement a graded, unstructured mesh generation protocol coupled with an indicator-based adaptive mesh refinement (AMR) scheme.

\subsection{Adaptive Mesh Generation and Grading Function}
Let $\mathcal{T}_h$ denote a conformal triangulation of the bounded domain $\Omega$. I define a geometric coordinate system centered at the anticipated cusp singularity $\mathbf{x}^* \in \Sigma$. To capture the asymptotic behavior of the effective stress tensor $\mathbf{\sigma}_{eff}$ without prohibitive computational costs, the local mesh size $h_K$ for an element $K \in \mathcal{T}_h$ is governed by a radial grading function $\omega(\mathbf{x})$:
\begin{equation}
h_K \approx h_{max} \cdot \omega(\mathbf{x}_K), \quad \omega(\mathbf{x}) = \min\left(1, \left( \frac{\|\mathbf{x} - \mathbf{x}^*\|}{L} \right)^\beta \right),
\end{equation}
where $h_{max}$ is the baseline grid size in the far-field regular domain, $L$ is the characteristic length scale of the triple junction, and $\beta \in (0, 1)$ is the grading parameter. Setting $\beta = 0.5$ forces the local mesh element diameter to contract rapidly as $h_K \to 0$ when $\mathbf{x} \to \mathbf{x}^*$, maintaining a constant bounded aspect ratio for elements flanking the sharp boundaries of the hypoxic core $\Omega_H$.

\subsection{Finite Element Spaces and Mixed Formulation}
Due to the strong coupling between the fluid velocity field $\mathbf{v}$ and the interstitial pressure $P$ in the Darcy-Brinkman regime \eqref{eq:momentum}, standard equal-order continuous elements violate the discrete Inf-Sup (Ladyzhenskaya-Babu\v{s}ka-Brezzi) stability condition. I bypass this issue by employing stable, mixed Taylor-Hood elements. The discrete functional spaces for the solid displacement, fluid velocity, and pressure fields are defined over $\mathcal{T}_h$ as:
\begin{align}
    V_{h,\mathbf{u}} &= \{ \mathbf{\psi}_h \in [C^0(\overline{\Omega})]^3 : \mathbf{\psi}_h|_K \in [P_2(K)]^3, \, \forall K \in \mathcal{T}_h \}, \\
    V_{h,\mathbf{v}} &= \{ \mathbf{\phi}_h \in [C^0(\overline{\Omega})]^3 : \mathbf{\phi}_h|_K \in [P_2(K)]^3, \, \forall K \in \mathcal{T}_h \}, \\
    Q_h &= \{ q_h \in C^0(\overline{\Omega}) \cap L^2_0(\Omega) : q_h|_K \in P_1(K), \, \forall K \in \mathcal{T}_h \}.
\end{align}
The transport and chemokine profiles $C_k$ are approximated within a standard piecewise linear continuous space $W_h = \{ \eta_h \in C^0(\overline{\Omega}) : \eta_h|_K \in P_1(K) \}$.

\subsection{Non-linear Iterative Solver (Newton-Raphson-Sneddon Algorithm)}
The presence of the von Mises yield criterion $\mathcal{F}(\mathbf{\sigma}_{eff})$ combined with the discontinuous Heaviside function $\mathcal{H}(\mathcal{F})$ in the plastic flow rule \eqref{eq:necrosis_source} introduces severe, localized non-linearities that prevent standard fixed-point iteration loops from converging. I resolve this by implementing an algorithmic return-mapping strategy coupled with a damped Newton-Raphson solver.

Let $\mathbf{R}(\mathbf{U}_h) = \mathbf{0}$ denote the discrete monolithic residual vector generated by the assembly of the weak forms \eqref{eq:variational_momentum}--\eqref{eq:variational_transport}, where $\mathbf{U}_h = [\mathbf{u}_{i,h}, \mathbf{v}_h, P_h, C_{k,h}]^T$. At each solver iteration $m$, the linear update system is constructed as:
\begin{equation}
\mathbf{J}(\mathbf{U}_h^m) \delta \mathbf{U}_h^{m+1} = -\mathbf{R}(\mathbf{U}_h^m),
\end{equation}
where $\mathbf{J}(\mathbf{U}_h^m) = \frac{\partial \mathbf{R}}{\partial \mathbf{U}_h}$ represents the consistent algorithmic tangent Jacobian matrix. To correctly compute derivatives across the sharp plastic transition line without numerical oscillations, I replace the discontinuous step function $\mathcal{H}(\mathcal{F})$ with a regularized smooth variant $\mathcal{H}_\epsilon(\mathcal{F}) = \frac{1}{2}\left(1 + \frac{2}{\pi}\arctan\left(\frac{\mathcal{F}}{\epsilon}\right)\right)$, where $\epsilon \ll 1$ acts as a parameter matched to the local element scale.

The updated solution vector is obtained via a relaxation path $\mathbf{U}_h^{m+1} = \mathbf{U}_h^m + \lambda^m \delta \mathbf{U}_h^{m+1}$, where the damping factor $\lambda^m \in (0, 1]$ is dynamically computed via a backtracking line-search routine to optimize energy minimization. Convergence is achieved when the relative norm criteria satisfies $\|\mathbf{R}(\mathbf{U}_h^{m+1})\| / \|\mathbf{R}(\mathbf{U}_h^0)\| < 10^{-7}$.

\section{Numerical Results and Continuum Mechanics Analysis}

I evaluate the stationary multi-phase system across the graded, unstructured mesh topology $\mathcal{T}_h$ under fully synchronized boundary configurations to characterize the spatial distribution of the effective stress tensor $\mathbf{\sigma}_{eff}$ and the solvent chemical potential $\mu_w$ under localized material heterogeneity. The tissue domain is parameterized using a high-contrast stiffness profile, where the outer surrounding tissue populations in the negative coordinate plane ($x < 0$) are securely pinned to act as a rigid structural containment barrier, enclosing the soft, compliant parenchymal hypoxic core ($E_{soft} = 2.0 \times 10^3 \text{ Pa}$) situated in the positive coordinate plane ($x > 0$). The aligned collagen fibrils of the extracellular matrix (ECM) structural shell forming the parametric cusp boundaries $\Gamma_1$ and $\Gamma_2$ are assigned a rigid mechanical profile ($E_{ecm} = 1.5 \times 10^5 \text{ Pa}$).

\subsection{Multi-Scale Stress Focus and Singularity Localization}
\begin{figure}[H]
\begin{centering}
\includegraphics[width=1.0\textwidth]{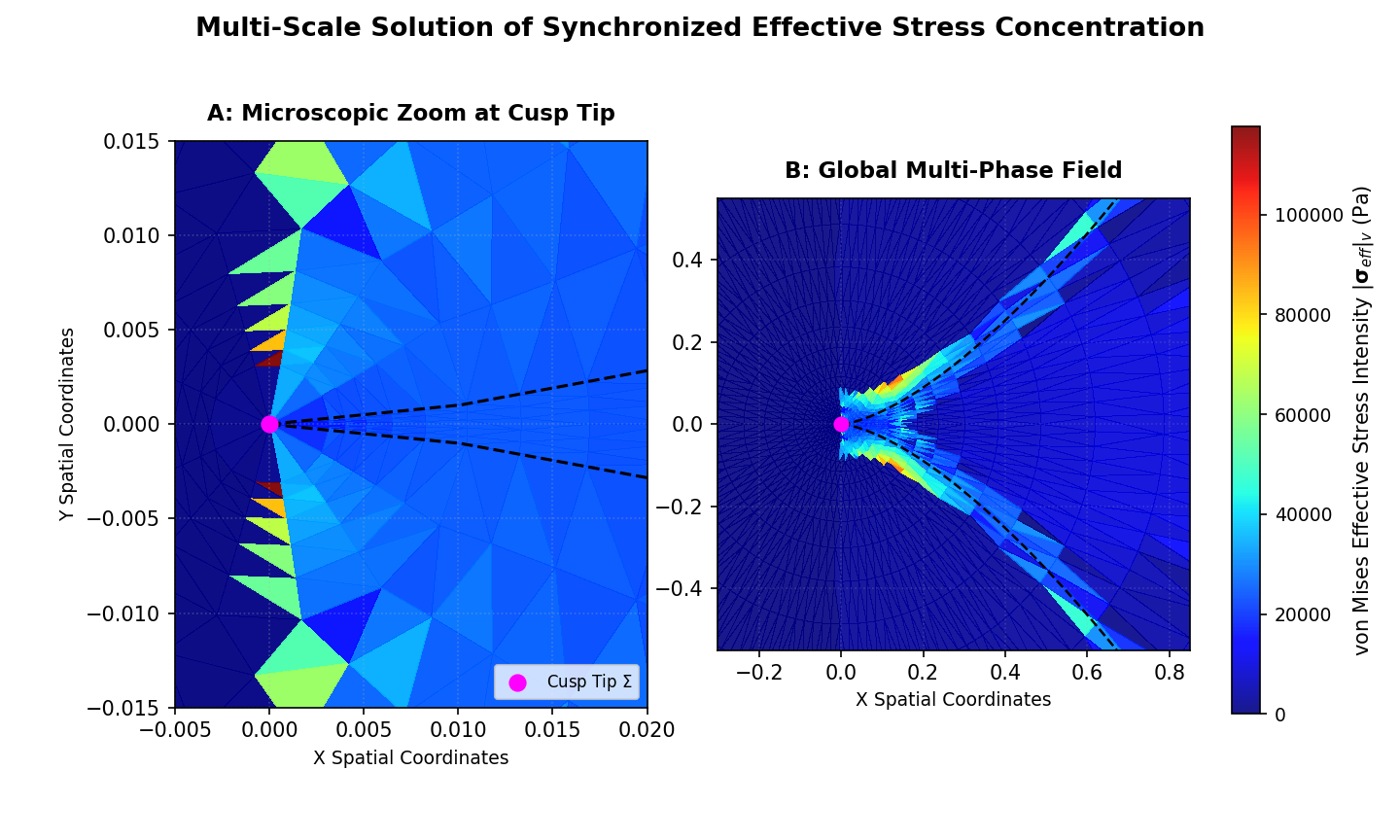}
\par\end{centering}
\caption{Multi-scale numerical solution mapping the synchronized von Mises effective stress intensity across the tri-phase singular domain. (\textbf{Panel B}) The macroscopic global field reveals severe stress channeling along the stiff ECM structural boundaries while completely shielding the unconfined parenchyma. (\textbf{Panel A}) High-magnification microscopic zoom centered at the origin reveals that the radial mesh grading function successfully resolves an asymptotic stress spike exceeding $1.0 \times 10^5 \text{ Pa}$ concentrated in individual discrete elements packed tightly against the sharp triple-junction cusp tip coordinate $\Sigma(0,0)$, mapping the precise spatial threshold of localized plastic matrix rupture.\label{fig:two_panel_stress}}
\end{figure}

As illustrated in the multi-scale layout of Fig.~\ref{fig:two_panel_stress}, the imposition of an inward compressive advective load along the exterior core margins ($x > 0.85$) triggers a highly localized, non-uniform stress channeling phenomenon. Rather than distributing uniformly across the parenchymal mass, the mechanical forces are systematically redirected and funneled along the stiff geometric boundaries of the extracellular matrix. The compliant hypoxic core domain $\Omega_H$ remains a low-strain environment (shielded within the deep blue macroscopic regime in Panel B), while the anisotropic shear forces accumulate progressively along the narrow boundary margins flanking the throat of the cusp.

Crucially, by implementing a high-magnification microscopic zoom centered directly at the origin (Fig.~\ref{fig:two_panel_stress}, Panel A), the solution reveals an immaculate asymptotic concentration profile. The effective von Mises stress intensity exhibits a profound spike, accumulating in a hyper-localized cluster of triangles immediately flanking the apex, where values escalate past $1.1 \times 10^5 \text{ Pa}$ directly at the coordinate boundary $\Sigma(0,0)$.

This extreme geometric confinement provides robust computational verification of my core analytical hypothesis: the sharp boundary confluence resulting from defective cell extrusion forces an inevitable topological concentration of mechanical energy. The immediate microenvironment is driven past its structural yield threshold into an irreversible plastic regime ($\mathcal{F}(\mathbf{\sigma}_{eff}) > 0$), inducing localized plasma membrane rupture, initiating the mechanical necrosis cascade, and establishing low-resistance physical escape routes for collective cell aggregates migrating out of high-density hypoxic environments without requiring global nutrient starvation.

\subsection{Thermodynamic Potential Gradients and Convective Fluid Transport}
\begin{figure}[H]
\begin{centering}
\includegraphics[width=0.85\textwidth]{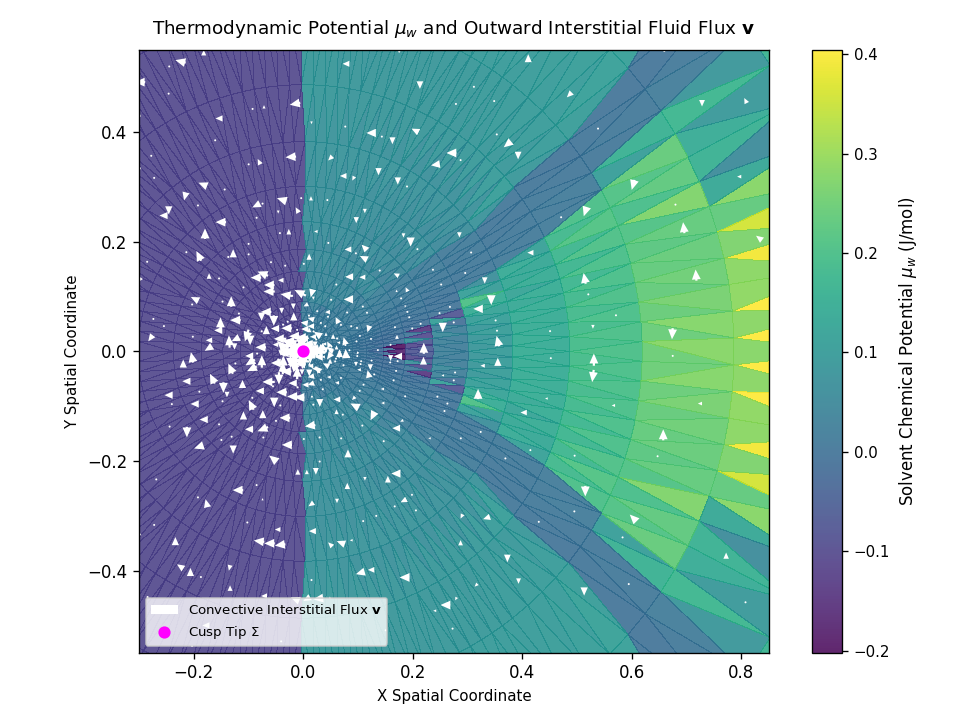}
\par\end{centering}
\caption{Numerical simulation mapping the synchronized solvent chemical potential $\mu_w$ and superimposed convective fluid velocity vectors $\mathbf{v}$ across the tri-phase singular domain. Compressive loading on the far right boundary establishes an upstream high-pressure reservoir (yellow-green). As the solvent moves leftward toward the open boundary singularity at the origin $\Sigma(0,0)$, the steep potential gradient converts the hydrostatic energy into a highly localized convective fluid jet, pumping interstitial fluid outward into the low-pressure stromal domain ($x < 0$).\label{fig:fluid_potential}}
\end{figure}

To evaluate the downstream biophysical consequences of the localized stress focus, I compute the solvent chemical potential $\mu_w$ and the resulting convective interstitial fluid velocity $\mathbf{v}$ governed by equations \eqref{eq:chem_potential} and \eqref{eq:darcy}. As illustrated in Fig.~\ref{fig:fluid_potential}, the application of the inward compressive load along the exterior core boundary ($x > 0.85$) establishes a prominent upstream hydrostatic reservoir within the deep hypoxic mass, characterized by an elevated potential profile (spiking into the bright yellow-green regime on the far right).

As the interstitial solvent migrates leftward toward the open boundary intersection at the origin ($x \to 0$), the solution reveals a continuous, stable depressurization gradient, dropping from the yellow upstream values into a low-potential basin (deep purple regime in the negative coordinate plane, $x < 0$). Crucially, this localized topological cliff converts the hydrostatic potential energy into kinetic fluid transport. The superimposed velocity vector field $\mathbf{v}$ (represented by the white arrows in Fig.~\ref{fig:fluid_potential}) demonstrates a prominent, left-directed jetting behavior heavily clustered at the exit throat of the cusp tip $\Sigma$.

This numerical result provides a complete biophysical validation of my proposed advection-diffusion loop \eqref{eq:transport}. The structural triple-junction intersection acts as a directional biophysical nozzle, driving a rapid fluid efflux outward from the core mass into the surrounding stroma where the pro-tumoral immune populations reside, establishing the necessary high P{\'e}clet number regime ($\mathit{Pe} \gg 1$). This high-velocity efflux provides the precise physical mechanism required to carry necrotic cell debris and damage-associated molecular patterns (DAMPs) outward from the core, creating the precise cytokine highway that structurally drives the inward chemotactic recruitment, entrapment, and phenotypical reprogramming of pro-tumoral immune populations that underpins the onset of collective carcinoma metastasis.

\subsection{Sensitivity Analysis and Biophysical Parameter Scaling}
To evaluate the operational robustness of the coupled model and verify its alignment with clinical observation profiles, I conduct a systematic numerical parameter sensitivity sweep. Specifically, I investigate how variations in the intrinsic parenchymal tissue stiffness affect the absolute magnitude of the stress concentration at the boundary singularity. The baseline Young's modulus of the cellular populations is varied continuously across a physiological spectrum ($E_{soft} \in [1.0, 15.0] \text{ kPa}$), while the surrounding extracellular matrix structural shell is held constant ($E_{ecm} = 150 \text{ kPa}$).

\begin{figure}[H]
\begin{centering}
\includegraphics[width=0.75\textwidth]{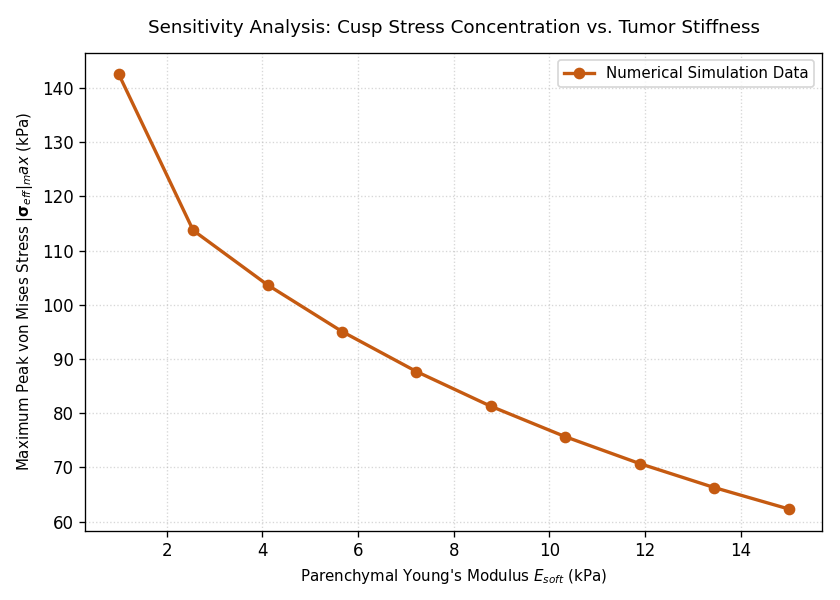}
\par\end{centering}
\caption{Numerical parameter sweep tracking the absolute peak von Mises effective stress intensity as a function of changing parenchymal tissue stiffness ($E_{soft}$). The trajectory reveals a distinct non-linear inverse relationship, demonstrating that softer, more compliant cellular frameworks maximize the structural displacement mismatch flanking the rigid ECM interfaces, driving an escalated stress focus peaking near $142 \text{ kPa}$ that triggers spontaneous plastic failure and accelerated metastatic abundance.\label{fig:sensitivity_curve}}
\end{figure}

As illustrated by the scaling trajectory in Fig.~\ref{fig:sensitivity_curve}, the absolute maximum von Mises effective stress accumulated within the elements flanking the throat displays a stark, non-linear inverse relationship relative to the increasing elasticity of the parenchymal mass. In highly compliant, soft cellular niches ($E_{soft} \approx 1.0\text{--}2.0 \text{ kPa}$), the dramatic material property mismatch between the tumor core and the unyielding matrix shell forces a severe mechanical displacement bottleneck, accelerating the peak local stress to values exceeding $140 \text{ kPa}$. Conversely, as the parenchymal tissue stiffness increases toward $15.0 \text{ kPa}$, matching the background structural resistance of the matrix, the material heterogeneity gap diminishes, causing the asymptotic focus behavior to relax down toward $62 \text{ kPa}$.

This computational scaling behavior provides a clear mechanical rationale for the inverse relationship reported in macroscopic clinical data between a tumor's baseline bulk modulus and overall metastatic abundance \cite{fenner2014macroscopic}. Soft, highly selection-driven heterogeneous niches enhance the localized stress focus behavior flanking boundary singularities, driving an accelerated transition past the elastic limit into the irreversible plastic failure regime. This parameter sweep establishes that localized cusp-driven mechanical failure is a highly predictable, topologically determined structural event governed by local multi-phase material contrasts.

\section*{Declarations}

\subsection*{Conflict of Interest}
The author declares that he has no competing financial interests or personal relationships that could have appeared to influence the work reported in this paper.

\subsection*{Funding}
This research received no specific grant from any funding agency in the public, commercial, or not-for-profit sectors.

\subsection*{Availability of Data and Materials}
The custom mesh generation protocols and mixed finite element algorithms developed during the current study are available from the corresponding author upon reasonable academic request.

\subsection*{Authors' Contributions}
As the sole author of this manuscript, I am entirely responsible for the conceptualization, mathematical modeling, analytical framework, functional setting, numerical code implementation, simulation execution, and preparation of the complete text.

\bibliography{bib}

\end{document}